\documentclass[11pt]{amsart}
\usepackage{amsmath,amsthm,amssymb,fullpage}
\usepackage{hyperref}

\newcommand{\bC}{\mathbb{C}}
\newcommand{\bD}{\mathbb{D}}
\newcommand{\bP}{\mathbb{P}}
\newcommand{\bN}{\mathbb{N}}
\newcommand{\bR}{\mathbb{R}}
\newcommand{\Id}{\mathrm{Id}}
\newcommand{\FS}{\operatorname{FS}}
\newcommand{\rd}{\mathrm{d}}
\newcommand{\ind}{\mathbf{1}}
\DeclareMathOperator{\dive}{div}
\DeclareMathOperator{\Crit}{Crit}
\DeclareMathOperator{\PGL}{PGL}
\DeclareMathOperator{\ord}{ord} 
\DeclareMathOperator{\supp}{Supp} 
\theoremstyle{plain}
\newtheorem{mainth}{Theorem}
\newtheorem{lemma}{Lemma}[section]
\theoremstyle{remark}
\newtheorem{fact}{Fact}[section]
\newtheorem{remark}{Remark}[section]
\newtheorem*{acknowledgement}{Acknowledgement}

\numberwithin{equation}{section}
\makeatletter
\@namedef{subjclassname@2020}{\textup{2020} Mathematics Subject Classification}
\makeatother

\begin{document}
\title[Volume estimates and quantitative equidistribution]{Volume estimates and quantitative equidistribution of periodic points in complex dynamics}
\author{Y\^usuke Okuyama}
\address{Division of Mathematics, Kyoto Institute of Technology, Sakyo-ku, Kyoto 606-8585 JAPAN}
\email{okuyama@kit.ac.jp}
\keywords{rational function, volume estimates, mean proximity,
periodic points, quantitative equidistribution}
\subjclass[2020]{Primary 37F10; Secondary 30C15, 30D35}
\date{\today}

\begin{abstract}
We show that for every complex rational function $f$ on $\bP^1$
of degree $d>1$, the Fubini-Study area of the set of points $z$
such that the chordal distance between $z$ and $f^n(z)$ is less than $e^{-s}$
admits an exponential upper bound in $s/n$, uniformly in $n\in\bN$
and $s\ge 0$.
The decay rate can be taken to be an absolute positive constant
times $1/(d-1)$, and this order is asymptotically best possible
as $d\to\infty$.
We deduce an $O(n)$ estimate for the logarithmic mean proximity between
$f^n$ and the identity and an $O(n/d^n)$ estimate for the equidistribution
of the fixed points of $f^n$ towards the canonical equilibrium measure of $f$
for $C^2$ test functions.
\end{abstract}
\maketitle

\section{Introduction}

Set $\bN=\{1,2,\ldots\}$. We identify $\bP^1=\bP^1(\bC)$ with $\bC\cup\{\infty\}$ and denote
by $\Id$ the identity function on $\bP^1$,
by $[\cdot,\cdot]_{\bP^1}$ the normalized chordal metric on $\bP^1$,
by $\omega_{\FS}$ the Fubini--Study area form on $\bP^1$ of total mass $1$,
by $m_1$ the $1$-dimensional Lebesgue measure on $\bR$,
and by $m_2$ the $2$-dimensional Lebesgue measure on $\bC\cong\bR^2$.
For any $z,w\in\bC$, 
\begin{gather*}
 [z,w]_{\bP^1}=\frac{|z-w|}{\sqrt{1+|z|^2}\sqrt{1+|w|^2}}
 \quad\text{and}\quad
 \omega_{\FS}(z)=\frac{m_2(z)}{\pi(1+|z|^2)^2}.
\end{gather*}
For each rational function $f\in\bC(z)$ on $\bP^1$, we denote 
by $f^n$ the $n$th iterate of $f$ on $\bP^1$ for every $n\in\bN$,
so that $f^n=f\circ f^{n-1}$, $f^0=\Id$.

\subsection{Volume and mean proximity estimates}

Our principal result is the following volume estimate,
which ultimately reduces to Fatou's upper bound on the number of
(super)attracting cycles.

\begin{mainth}\label{th:volume}
Fix any $c_0\in(0,1/(4(4\sqrt{2}+\sqrt{34+4\sqrt{2}})^2))$.
Then for every rational function
$f\in\bC(z)$ on $\bP^1$ of degree $d>1$, there is a constant $C>0$
such that for every $n\in\bN$ and every $s\ge 0$,
\begin{gather}
 \omega_{\FS}\bigl(\{z\in\bP^1:\,[f^n(z),z]_{\bP^1}<e^{-s}\}\bigr)
 \le C\exp\Bigl(-\frac{c_0}{d-1}\frac{s}{n}\Bigr),\label{eq:volume}
\end{gather}
where the order $1/(d-1)$ of the decay rate is asymptotically best possible as $d\to\infty$.
\end{mainth}

For every rational function $f\in\bC(z)$ on $\bP^1$ of degree $d>1$
and every $n\in\bN$, the volume estimate \eqref{eq:volume} yields
the (logarithmic) mean proximity estimate
\begin{multline}
 m(f^n,\Id):=\int_{\bP^1}\log[f^n,\Id]_{\bP^1}\,\omega_{\FS}
 =-\int_{\bP^1}\int_{[f^n(z),z]_{\bP^1}}^1\frac{\rd r}{r}\,\omega_{\FS}(z)\\
 =-\int_0^1\omega_{\FS}\bigl(\{z\in\bP^1:\,[f^n(z),z]_{\bP^1}<r\}\bigr)
 \frac{\rd r}{r}\ge -C\int_0^1 r^{c_0/((d-1)n)}\frac{\rd r}{r}
 =-\frac{C(d-1)}{c_0}n\label{eq:initial}
\end{multline}
between $f^n$ and the identity function $\Id$ on $\bP^1$.

\subsection{Quantitative equidistribution of periodic points}

For every $f\in\bC(z)$ of degree $d>1$ and every
$n\in\bN$, we regard the effective divisor $[f^n=\Id]$ on $\bP^1$
of all solutions $z\in\bP^1$ of the equation $f^n(z)=z$
as the purely atomic Radon measure $\sum_{z\in\supp[f^n=\Id]}\ord_z[f^n=\Id]\delta_z$
on $\bP^1$, where $\delta_z$ is the Dirac measure at $z$.
The canonical equilibrium measure of $f$ on $\bP^1$ is given as the weak limit
\begin{gather*}
 \mu_f=\lim_{n\to\infty}\frac{(f^n)^*\omega_{\FS}}{d^n}
\end{gather*}
on $\bP^1$. 
As an application of \eqref{eq:initial} (so of \eqref{eq:volume}), 
for every rational function $f\in\bC(z)$ of degree $d>1$, 
every $n\in\bN$, and every $C^2$ test function $\phi$ on $\bP^1$, 
by integration by parts, we have
\begin{gather}
 \biggl|\int_{\bP^1}\phi\,\Bigl(\frac{[f^n=\Id]}{d^n+1}-\mu_f\Bigr)\biggr|
 \le \biggl(\sup_{\bP^1}\Bigl|\frac{\rd\rd^c\phi}{\omega_{\FS}}\Bigr|\biggr)
 \cdot\frac{|m(f^n,\Id)|+\dfrac{C_f C_\omega}{d-1}}{d^n+1}
 =O\Bigl(\frac{n}{d^n}\Bigr)\quad\text{as }n\to\infty,\label{eq:equidist}
\end{gather}
where $C_f:=\sup_{\bP^1}((f^*\omega_{\FS})/\omega_{\FS})>0$ and
$C_\omega:=\bigl|\int_{\bP^1}\log[w,\cdot]_{\bP^1}\omega_{\FS}\bigr|>0$
for any $w\in\bP^1$, and where and below
the Laplacian $\rd\rd^c$ is normalized as $\rd\rd^c\log|z|=\delta_0$ on $\bC$. 
By interpolation theory for Banach spaces, 
the above quantitative equidistribution estimate of periodic points
can be stated in a more general form:
for every $\alpha\in(0,2]$ and every $C^\alpha$ test function $\phi$ on $\bP^1$, 
the left hand side of \eqref{eq:equidist} is $O((n/d^n)^{\alpha/2})$ as $n\to\infty$.

In Section \ref{sec:volume}, we first establish an integral estimate
for the truncated logarithm and then show Theorem \ref{th:volume}
by applying the estimate to convolutions of a compactly supported
vector field and indicator functions.
In Section \ref{sec:equidistribution}, we show the inequality in
\eqref{eq:equidist} by integration by parts.

\section{Proof of Theorem \ref{th:volume}}\label{sec:volume}

For every $a\in\bC$ and every $r>0$, set
$\bD_r(a)=\{z\in\bC:|z-a|<r\}$, $\bD_r=\bD_r(0)$, and $\bD=\bD_1$.
For every $0<r<R$, set $A(r,R):=\bD_R\setminus\overline{\bD_r}$.
For every $x\in\bR$, set $x_+:=\max\{x,0\}$,
and for every $x>0$, set $\log^+x:=(\log x)_+$.
All $L^p$ norms, $p\in[1,\infty]$, in this section are for $\bC$-valued functions on $(\bC,m_2)$.

For a rational function $f\in\bC(z)$ on $\bP^1$ of degree $d>1$,
we denote by $\Crit(f)$ the set of critical points of $f$ in $\bP^1$,
so that $f(\Crit(f))$ is the set of critical values of $f$ in $\bP^1$. Set
\begin{gather*}
 R(f):=\#\bigl(f(\Crit(f))\bigr).
\end{gather*}
Then for every $w\in\bC$, noting that $\Crit(f^n-w)=\Crit(f^n)$
since $\deg_z(f^n-w)=\deg_{f^n(z)}(\Id-w)\cdot\deg_z (f^n)=\deg_z (f^n)$
for every $z\in\bP^1$, that
$\Crit(f^n)=\bigcup_{i=0}^{n-1}(f^i)^{-1}(\Crit(f))$ so
$f^n(\Crit(f^n))=\bigcup_{i=0}^{n-1}f^{n-i}(\Crit(f))$,
and that every solution $z\in\bC$ of the equation $f^n(z)-w=z$ such that $|(f^n)'(z)|=|(f^n-w)'(z)|<1$ is a (super)attracting fixed point of $f^n-w$ on $\bP^1$, 
by Fatou's upper bound on counting (super)attracting cycles (see e.g. \cite[Theorem 6.6, p.~6-4]{Milnor}) and the Riemann-Hurwitz formula, we have
\begin{multline*}
 \#\Bigl(\bC\cap((f^n-\Id)^{-1}(w))\cap((f^n)')^{-1}(\bD)\Bigr)
 \le \#\bigl((f^n-w)(\Crit(f^n-w))\bigr)
 =\#\bigl((f^n-w)(\Crit(f^n))\bigr)\\
 =\#\Bigl((\Id-w)\bigl(f^n(\Crit(f^n))\bigr)\Bigr)
 =R(f^n) \le n R(f)\le n(2d-2).
\end{multline*}
On the other hand,
for all but finitely many $w\in\bC$, we also have $\#\{z\in\bC:f^n(z)-w=z\}=\deg(f^n-\Id)\le d^n+1$.

\begin{fact}\label{fact:ibp}
For every locally Lipschitz $\bC$-valued function $\phi$ on $\bC\cong\bR^2$,
both $\partial_x\phi$ and $\partial_y\phi$ exist at $m_2$-a.e.\ $z=x+iy\in\bC$.
Moreover, for any two locally Lipschitz $\bC$-valued functions
$\phi$ and $\psi$ on $\bC\cong\bR^2$,
at least one of which has compact support in $\bC$, we have the integrations by parts formula
\begin{gather}
 \int_{\bC}\phi\,(\partial_z\psi)m_2
 =-\int_{\bC}\psi\,(\partial_z\phi)m_2,\quad\text{and}\quad
 \int_{\bC}\phi\,(\partial_{\overline{z}}\psi)m_2
 =-\int_{\bC}\psi\,(\partial_{\overline{z}}\phi)m_2,\label{eq:byparts}
\end{gather}
from the fundamental theorem of calculus in one variable
and Fubini's theorem
(see, e.g., \cite[Theorem 7.20, p.~148, and Theorem 8.8(c), pp.~164--165]{Rudin}).
For any locally Lipschitz $\bC$-valued function $u$ on $\bC\cong\bR^2$
and any $h\in\bC\cong\bR^2$,
by the fundamental theorem of calculus applied to
$t\mapsto\phi(z-th)$ for every $\phi\in C_c^\infty(\bC)$
and integrating by parts, 
\begin{gather}
 u(z+h)-u(z)=\int_0^1\bigl(h\cdot(\partial_z u)(z+th)+\overline{h}\cdot(\partial_{\overline{z}}u)(z+th)\bigr)\,\rd t\label{eq:translation}
\end{gather}
in the sense of distributions on $\bC$ and thus at $m_2$-a.e.\ $z\in\bC$,
noting that both sides are locally integrable on $\bC$.
\end{fact}

We identify each vector field $X$ on $\bC\cong\bR^2$ with
a $\bC$-valued function on $\bC$. For every locally Lipschitz vector field $X$
on $\bC$ and $m_2$-a.e.\ $z=x+iy\in\bC$, $x=\Re z,y=\Im z$, we have the divergence formula
\begin{gather}
  \dive X=\partial_x\Re X+\partial_y\Im X
 =\Re\bigl(\partial_x X-i\partial_y X\bigr)=2\Re\bigl(\partial_z X\bigr).\label{eq:div}
\end{gather}
On $m_2$-a.e.\ $\{X\ne 0\}$, we have 
\begin{gather*}
 2|X|\partial_z(|X|)=\partial_z(|X|^2)=\partial_z(X\overline{X})
 =(\partial_z X)\overline{X}+X\overline{\partial_{\overline{z}}X},
\end{gather*}
and in turn
\begin{gather}
 2\bigl|\partial_z(|X|)\bigr|\le|\partial_z X|+|\partial_{\overline{z}}X|
 \quad m_2\text{-a.e.\ on }\bC.\label{eq:HS}
\end{gather}

\subsection{Integral estimate for the truncated logarithm}
For any $\sigma<\tau$ in $\bR$, let $u_{\sigma,\tau}$, $U_{\sigma,\tau}$, and $W_{\sigma,\tau}$
be the Lipschitz functions on $\bP^1$ given for every $w\in\bC\setminus\{0\}$ by
\begin{gather}
 u_{\sigma,\tau}(w)=\min\{\tau-\sigma,(\tau-\log|w|)_+\}=\begin{cases}
  \tau-\sigma&\text{if }|w|\le e^\sigma,\\
  \tau-\log|w|&\text{if }w\in A(e^\sigma,e^\tau),\\
  0&\text{if }|w|\ge e^\tau,
 \end{cases}\label{eq:truncated}\\
 U_{\sigma,\tau}(w)=\frac{2}{\overline{w}}\int_0^{|w|}\ind_{(e^\sigma,e^\tau)}(r)\rd r
=\begin{cases}
  0&\text{if }|w|\le e^\sigma,\\
  2(|w|-e^\sigma)/\overline{w}&\text{if }w\in A(e^\sigma,e^\tau),\\
  2(e^\tau-e^\sigma)/\overline{w}&\text{if }|w|\ge e^\tau,
 \end{cases}\quad\text{and}\notag\\
 W_{\sigma,\tau}(w)=\frac{1}{w^2}\int_0^{|w|}2r\cdot\ind_{(e^\sigma,e^\tau)}(r)\rd r
=\begin{cases}
  0&\text{if }|w|\le e^\sigma,\\
  (|w|^2-e^{2\sigma})/w^2&\text{if }w\in A(e^\sigma,e^\tau),\\
  (e^{2\tau}-e^{2\sigma})/w^2&\text{if }|w|\ge e^\tau,
 \end{cases}\notag
\end{gather}
where $\ind$ denotes the indicator function.
For every rational function $f\in\bC(z)$
on $\bP^1$ of degree $d>1$ and every $n\in\bN$, set
\begin{gather}
 u_n:=u_{\sigma,\tau}\circ(f^n-\Id),\quad U_n:=U_{\sigma,\tau}\circ(f^n-\Id),
 \quad\text{and}\quad W_n:=W_{\sigma,\tau}\circ(f^n-\Id)\quad\text{on }\bC.\label{eq:pullback}
\end{gather}
Then $u_n$, $U_n$, and $W_n$ are locally Lipschitz on $\bC$, and
$u_n(\bC)\subset[0,\tau-\sigma]$, $|U_n|\le 2$, and $|W_n|\le 1$ on $\bC$.

\begin{lemma}\label{lem:directional}
For any $\sigma<\tau$ in $\bR$, every rational function $f\in\bC(z)$ on $\bP^1$ of degree $d>1$,
every $n\in\bN$, and every compactly supported Lipschitz
vector field $X$ on $\bC\cong\bR^2$, we have
\begin{multline}
 \biggl|\int_{\bC}u_n(\dive X)m_2\biggr|
 \le 2\|\partial_z X\|_1+3\|\partial_{\overline{z}}X\|_1\\
 +4\sqrt{2\pi n(2d-2)(\tau-\sigma)}\,\|X\|_{L^2((f^n-\Id)^{-1}(\bD_{e^{\tau}}))}
 +4\pi(d^n+1)e^{\tau}\|X\|_\infty.
 \label{eq:directional}
\end{multline}
\end{lemma}

The proof is in $2$ steps by change of variables,
integration by parts, and the Cauchy-Schwarz inequality.

\subsection*{Step 1}
Pick any $f\in\bC(z)$ of degree $d>1$ and any $n\in\bN$. 
For any $\sigma,\tau\in\bR$, $\sigma<\tau$, 
by change of variables (see e.g.\ \cite[Chapter I, (1.17), and Chapter III, p.~168, just before (7.6)]{Demailly}), we have not only
\begin{multline}
 \int_{((f^n-\Id)^{-1}(A(e^\sigma,e^\tau)))\cap((f^n)')^{-1}(\bD)}\frac{|(f^n)'(z)-1|^2}{|f^n(z)-z|^2}m_2(z)\\
 =\int_{(f^n-\Id)^{-1}(A(e^\sigma,e^\tau))}
 \ind_{((f^n)')^{-1}(\bD)}(z)\frac{|(f^n)'(z)-1|^2}{|f^n(z)-z|^2}m_2(z)\\
 =\int_{A(e^\sigma,e^\tau)}
 \frac{\displaystyle\sum_{z\in\bC\cap((f^n-\Id)^{-1}(w))}
 \ind_{((f^n)')^{-1}(\bD)}(z)}{|w|^2}m_2(w)\\
 =\int_{A(e^\sigma,e^\tau)}
 \frac{\#(\bC\cap((f^n-\Id)^{-1}(w))\cap((f^n)')^{-1}(\bD))}{|w|^2}m_2(w)\\
 \le R(f^n)\cdot 2\pi\int_{e^{\sigma}}^{e^{\tau}}\frac{r\rd r}{r^2}
 =2\pi R(f^n)\log\frac{e^{\tau}}{e^{\sigma}}
 =2\pi R(f^n)(\tau-\sigma)\label{eq:energy}
\end{multline}
but also
\begin{multline}
 \int_{(f^n-\Id)^{-1}(A(e^\sigma,e^\tau))}\frac{|(f^n)'(z)-1|^2}{|f^n(z)-z|}m_2(z)
 =\int_{A(e^\sigma,e^\tau)}
   \frac{\#(\bC\cap((f^n-\Id)^{-1}(w)))}{|w|}m_2(w)\\
 \le (d^n+1)\cdot 2\pi\int_{e^{\sigma}}^{e^{\tau}}\frac{r\rd r}{r}
 \le 2\pi(d^n+1)e^{\tau}.\label{eq:otherarea}
\end{multline}

\subsection*{Step 2}
Pick any $\sigma<\tau$ in $\bR$. On $A(e^\sigma,e^\tau)$, we have
\begin{gather*}
 2\partial_w u_{\sigma,\tau}(w)=-\partial_w\log|w|^2
 =-\frac{\overline{w}}{|w|^2}=-\frac{1}{w},\quad
 \partial_w U_{\sigma,\tau}(w)=\frac{1}{|w|},
 \quad\text{and}\quad \partial_{\overline{w}} W_{\sigma,\tau}(w)=\frac{1}{w}.
\end{gather*}
Pick any $f\in\bC(z)$ of degree $d>1$ and any $n\in\bN$.
On $\bC\cap((f^n-\Id)^{-1}(A(e^\sigma,e^\tau)))$, we have
\begin{align}
 2\partial_z u_n
 &=2\partial_z\bigl(u_{\sigma,\tau}\circ(f^n-\Id)\bigr)
 =\bigl((2\partial_w u_{\sigma,\tau})\circ(f^n-\Id)\bigr)\bigl((f^n)'-1\bigr)\label{eq:zderiv}\\
 &=-\frac{(f^n)'-1}{f^n-\Id}
 =\frac{\overline{(f^n)'-1}}{f^n-\Id}-2\frac{\Re((f^n)'-1)}{f^n-\Id}
 =\partial_{\overline{z}}W_n-2\frac{\Re((f^n)'-1)}{f^n-\Id},\notag\\
 \partial_z U_n
&=\frac{(f^n)'-1}{|f^n-\Id|},\label{eq:zderivU}
\end{align}
and 
\begin{multline*}
 \frac{|\Re((f^n)'-1)|}{|f^n-\Id|}
 -\Re\partial_z U_n
 =\frac{|\Re((f^n)'-1)|-\Re((f^n)'-1)}{|f^n-\Id|}
 =2\frac{(1-\Re((f^n)'))_+}{|f^n-\Id|}\\
 =\frac{(1-|(f^n)'|^2+|(f^n)'-1|^2)_+}{|f^n-\Id|}
 \le \frac{(1-|(f^n)'|^2)_+}{|f^n-\Id|}
 +\frac{|(f^n)'-1|^2}{|f^n-\Id|}\\
 =\frac{(1+|(f^n)'|)(1-|(f^n)'|)_+}{|f^n-\Id|}
 +\frac{|(f^n)'-1|^2}{|f^n-\Id|}
 \le 2\frac{(1-|(f^n)'|)_+}{|f^n-\Id|}
 +\frac{|(f^n)'-1|^2}{|f^n-\Id|}.
\end{multline*}
Hence for every compactly supported Lipschitz vector field $X$ on $\bC$ as in \eqref{eq:directional}, noting that, by integration by parts \eqref{eq:byparts}, 
\begin{gather*}
 \Re\int_{\bC}|X|\partial_z U_n\,m_2
 =-\Re\int_{\bC}U_n\partial_z(|X|)m_2
 \le \|U_n\|_\infty\bigl\|\partial_z(|X|)\bigr\|_1
 \le 2\bigl\|\partial_z(|X|)\bigr\|_1,
\end{gather*}
we have
\begin{multline*}
 \int_{(f^n-\Id)^{-1}(A(e^\sigma,e^\tau))}|X|\frac{|\Re((f^n)'-1)|}{|f^n-\Id|}m_2-2\bigl\|\partial_z(|X|)\bigr\|_1\\
 \le
 \int_{(f^n-\Id)^{-1}(A(e^\sigma,e^\tau))}|X|
 \biggl(2\frac{(1-|(f^n)'|)_+}{|f^n-\Id|}+\frac{|(f^n)'-1|^2}{|f^n-\Id|}\biggr)m_2,
\end{multline*}
and then noting also that, by \eqref{eq:HS}, 
\begin{gather*}
 \|W_n\|_\infty\|\partial_{\overline{z}}X\|_1+4\bigl\|\partial_z(|X|)\bigr\|_1
 \le\|\partial_{\overline{z}}X\|_1+2\bigl(\|\partial_z X\|_1+\|\partial_{\overline{z}}X\|_1\bigr)
 =2\|\partial_z X\|_1+3\|\partial_{\overline{z}}X\|_1
\end{gather*}
and that the rational lemniscates
$\bC\cap((f^n-\Id)^{-1}(\partial\bD_{e^{\sigma}}))$
and $\bC\cap((f^n-\Id)^{-1}(\partial\bD_{e^{\tau}}))$
are both $m_2$-null subsets in $\bC$,
also by the divergence formula \eqref{eq:div}, integration by parts \eqref{eq:byparts} 
three times, and \eqref{eq:zderiv} twice, we compute
\begin{multline}
 \biggl|\int_{\bC}u_n(\dive X)m_2\biggr|
 =\biggl|\Re\int_{\bC}2u_n(\partial_z X)m_2\biggr|
 =\biggl|-\Re\int_{\bC}X\bigl(2\partial_z u_n\bigr)m_2\biggr|\\
=\biggl|\Re\int_{(f^n-\Id)^{-1}(A(e^\sigma,e^\tau))}X\frac{(f^n)'-1}{f^n-\Id}m_2\biggr|
 \le\biggl|\int_{(f^n-\Id)^{-1}(A(e^\sigma,e^\tau))} X\frac{(f^n)'-1}{f^n-\Id}m_2\biggr|\\
 =\biggl|-\int_{\bC}X\partial_{\overline{z}}W_n\,m_2
 +2\int_{(f^n-\Id)^{-1}(A(e^\sigma,e^\tau))} X\frac{\Re((f^n)'-1)}{f^n-\Id}m_2\biggr|\\
 \le\|W_n\|_\infty\|\partial_{\overline{z}}X\|_1+2\int_{(f^n-\Id)^{-1}(A(e^\sigma,e^\tau))}|X|\frac{|\Re((f^n)'-1)|}{|f^n-\Id|}m_2\\
 \le\|W_n\|_\infty\|\partial_{\overline{z}}X\|_1+2\cdot 2\bigl\|\partial_z(|X|)\bigr\|_1
 +2\int_{(f^n-\Id)^{-1}(A(e^\sigma,e^\tau))}|X|
      \biggl(2\frac{(1-|(f^n)'|)_+}{|f^n-\Id|}+\frac{|(f^n)'-1|^2}{|f^n-\Id|}\biggr)m_2\\
 \le 2\|\partial_z X\|_1+3\|\partial_{\overline{z}}X\|_1
 +2\int_{(f^n-\Id)^{-1}(A(e^\sigma,e^\tau))}|X|
      \biggl(2\frac{(1-|(f^n)'|)_+}{|f^n-\Id|}+\frac{|(f^n)'-1|^2}{|f^n-\Id|}\biggr)m_2, \label{eq:localized}
\end{multline}
and we are done also by the Cauchy-Schwarz inequality, \eqref{eq:energy}, and 
\eqref{eq:otherarea}.

\begin{remark}
The following computation is not used in this paper but might be of independent interest.
When $X$ is, in addition, nonzero and supported in $\bC\setminus(f^n)^{-1}(\infty)$,
by \eqref{eq:zderivU} and integration by parts \eqref{eq:byparts}, we have
\begin{multline}
 \int_{(f^n-\Id)^{-1}(A(e^\sigma,e^\tau))}|X|\frac{|(f^n)'-1|^2}{|f^n-\Id|}m_2
 =\int_{\bC}|X|\overline{(f^n)'-1}\partial_z U_n\,m_2\\
 =-\int_{\bC}U_n\overline{(f^n)'-1}\partial_z(|X|)m_2
 \le 2\bigl\|\partial_z(|X|)\bigr\|_1\sup_{\supp X}|(f^n)'-1|.\label{eq:weightedarea}
\end{multline}
\end{remark}

\subsection{Preparatory estimates}

For any $0<s<R$ in $\bR$, we also set the compactly supported
Lipschitz vector field $K$ on $\bC$ by
\begin{gather*}
 K(z)=K_{s,R}(z):=
 \frac{z}{2\pi}\biggl(\frac{1}{\max\{s^2,|z|^2\}}-\frac{1}{R^2}\biggr)_+
 =
 \frac{1}{2\pi}\begin{cases}
  \displaystyle\frac{z}{s^2}-\frac{z}{R^2}
  & \text{on }\overline{\bD_s},\\
  \displaystyle\frac{1}{\,\overline{z}\,}-\frac{z}{R^2}
  & \text{on }A(s,R),\\
  0 & \text{on }\bC\setminus\bD_R,
 \end{cases}
\end{gather*}
so that $|K(z)|\le 1/(2\pi|z|)$ on $\bC\setminus\{0\}$ and that $m_2$-a.e.\ on $\bC$, 
\begin{gather}
 \pi\dive K=2\pi\Re\bigl(\partial_z K\bigr)=2\pi\partial_z K
 =\frac{\ind_{\bD_s}}{s^2}-\frac{\ind_{\bD_R}}{R^2}
 \quad\text{and}\quad
 2\pi\partial_{\overline{z}}K(z)=
 \begin{cases}
  0 & \text{on }(\bC\setminus\overline{\bD_R})\sqcup\bD_s,\\
  \displaystyle-\frac{1}{\overline{z}^2} & \text{on }
A(s,R),
 \end{cases}\label{eq:divK}
\end{gather}
and in turn
\begin{gather*}
 \|\partial_z K\|_1
 =\frac{1}{2\pi}\biggl(\Bigl(\frac{1}{s^2}-\frac{1}{R^2}\Bigr)\pi s^2
 +\frac{\pi(R^2-s^2)}{R^2}\biggr)
 =1-\frac{s^2}{R^2}\quad\text{and}\\
 \|\partial_{\overline{z}}K\|_1
 =\frac{1}{2\pi}\int_{A(s,R)}\frac{m_2(z)}{|z|^2}
 =\frac{1}{2\pi}\cdot 2\pi\int_s^R\frac{r\rd r}{r^2}
 =\log\frac{R}{s}.
\end{gather*}
For every bounded $m_2$-nonnull subset $E\subset\bC$,
we have $\partial_z(K*\ind_E)=(\partial_z K)*\ind_E$ and
$\partial_{\overline{z}}(K*\ind_E)
=(\partial_{\overline{z}}K)*\ind_E$ $m_2$-a.e.\ on $\bC$
by dominated convergence applied to the difference quotients
(see e.g.\ \cite[Theorem 1.34, (4), p.~26, and \S 1.37, p.~29]{Rudin}),
so that we have not only
\begin{multline}
 \frac{2\|(\partial_z K)*\ind_E\|_1
 +3\|(\partial_{\overline{z}}K)*\ind_E\|_1}{m_2(E)}
 \le\frac{\bigl(2\|\partial_z K\|_1
 +3\|\partial_{\overline{z}}K\|_1\bigr)\|\ind_E\|_1}{m_2(E)}\\
 =2\|\partial_z K\|_1+3\|\partial_{\overline{z}}K\|_1
 =2\Bigl(1-\frac{s^2}{R^2}\Bigr)+3\log\frac{R}{s}
 \label{eq:L1}
\end{multline}
(for the inequality, see e.g.\ the proof of
\cite[Theorem 8.14, (3), pp.~170--171]{Rudin}) but,
noting the following norm estimates
\begin{gather*}
 \bigl\|\ind_{\bD_{\sqrt{m_2(E)}}}K\bigr\|_1
 =\int_{\bD_{\sqrt{m_2(E)}}}|K|m_2\le 2\pi\int_0^{\sqrt{m_2(E)}}\frac{r\rd r}{2\pi r}
=\sqrt{m_2(E)}\quad\text{and}\\
\begin{cases}
 \displaystyle\bigl\|\ind_{\bC\setminus\bD_{\sqrt{m_2(E)}}}K\bigr\|_2^2
 =\int_{\bC\setminus\bD_{\sqrt{m_2(E)}}}|K|^2 m_2
 \le 2\pi\int_{\min\{R,\sqrt{m_2(E)}\}}^R\frac{r\rd r}{(2\pi r)^2}
 =\frac{1}{2\pi}\log^+\frac{R}{\sqrt{m_2(E)}}\quad\text{and}\\
  \displaystyle\bigl\|\ind_{\bC\setminus\bD_{\sqrt{m_2(E)}}}K\bigr\|_\infty
 \le
 \sup_{z\in\bC\setminus\bD_{\sqrt{m_2(E)}}}\frac{1}{2\pi|z|}
 =\frac{1}{2\pi\sqrt{m_2(E)}},
\end{cases}
\end{gather*}
also for each $p\in\{2,\infty\}$,
\begin{multline}
 \frac{\|K*\ind_E\|_p}{m_2(E)}
 \le\frac{\|(\ind_{\bD_{\sqrt{m_2(E)}}}K)*\ind_E\|_p
 +\|(\ind_{\bC\setminus\bD_{\sqrt{m_2(E)}}}K)*\ind_E\|_p}{m_2(E)}\\
 \le\frac{\|\ind_{\bD_{\sqrt{m_2(E)}}}K\|_1\cdot\|\ind_E\|_p}{m_2(E)}
 +\frac{\|\ind_{\bC\setminus\bD_{\sqrt{m_2(E)}}}K\|_p\cdot\|\ind_E\|_1}{m_2(E)}
 \le\frac{\sqrt{m_2(E)}\|\ind_E\|_p}{m_2(E)}
 +\bigl\|\ind_{\bC\setminus\bD_{\sqrt{m_2(E)}}}K\bigr\|_p\\
\le\begin{cases}
 \displaystyle
 \frac{\sqrt{m_2(E)}}{\sqrt{m_2(E)}}
 +\Bigl(\frac{1}{2\pi}\log^+\frac{R}{\sqrt{m_2(E)}}\Bigr)^{1/2}
    =1+\biggl(\frac{1}{2\pi}\log^+\frac{R}{\sqrt{m_2(E)}}\biggr)^{1/2} &\text{if }p=2,\\
 \displaystyle
 \frac{1}{\sqrt{m_2(E)}}+\frac{1}{2\pi\sqrt{m_2(E)}}
    =\frac{1+2\pi}{2\pi\sqrt{m_2(E)}} &\text{if }p=\infty\\
\end{cases}\label{eq:field}
\end{multline}
(for the first and second inequalities, see e.g.\ Minkowski's inequality \cite[Theorem 3.9, (1), p.~66]{Rudin} and \cite[Chapter 8, Exercise 4(a), p.~174]{Rudin}, respectively).

The following two lemmas might be of independent interest.

\begin{lemma}[{\em a priori} volume estimate]\label{lem:selection}
For every rational function $f\in\bC(z)$ of degree $d>1$,
every $a\in\bC$, every $r>0$, and every $\epsilon>0$ such that
\begin{gather*}
 \overline{\bD_r(a)}\cap\bigl(f(\Crit(f))\cup\{f(\infty)\}\bigr)=\emptyset
\quad\text{and}\quad
 2\epsilon\le\inf_{w\in\bD_r(a)}\Bigl(\inf_{z_1,z_2\in f^{-1}(w):\text{ distinct}}|z_1-z_2|\Bigr),
\end{gather*}
where the infimum in the second condition is $>0$ by the first one,
we have 
\begin{gather*}
 \inf_{g\in\bC(z)}m_2\Bigl(f^{-1}(\bD_r(a))\setminus
 \bigl((g\circ f-\Id)^{-1}(\bD_\epsilon)\bigr)\Bigr)
 \ge\frac{(d-1)\pi r^2}{\sup_{f^{-1}(\overline{\bD_r(a)})}|f'|^2}.
\end{gather*}
\end{lemma}

\begin{proof}
Pick any $g\in\bC(z)$. Under the assumption above, for every $w\in\bD_r(a)$, noting that
$\sup_{z\in f^{-1}(w)}\deg_z f=1$ and that
$\#\bigl(f^{-1}(w)\setminus((g\circ f-\Id)^{-1}(\bD_\epsilon))\bigr)\ge d-1$
(since if there are distinct $z_1,z_2\in f^{-1}(w)\cap(g\circ f-\Id)^{-1}(\bD_\epsilon)$,
then $2\epsilon\le|z_1-z_2|\le |z_1-g(w)|+|g(w)-z_2|<\epsilon+\epsilon=2\epsilon$, which is impossible), by change of variables, we have
\begin{multline*}
 (d-1)\pi r^2=\int_{\bD_r(a)}(d-1)m_2(w)
 \le\int_{\bD_r(a)}\#\bigl(f^{-1}(w)\setminus((g\circ f-\Id)^{-1}(\bD_\epsilon))\bigr)m_2(w)\\
 =\int_{\bD_r(a)}\sum_{z\in f^{-1}(w)}\ind_{\bC\setminus((g\circ f-\Id)^{-1}(\bD_\epsilon))}(z)m_2(w)
 =\int_{f^{-1}(\bD_r(a))}\ind_{\bC\setminus((g\circ f-\Id)^{-1}(\bD_\epsilon))}(z)|f'(z)|^2m_2(z)\\
 =\int_{f^{-1}(\bD_r(a))\setminus((g\circ f-\Id)^{-1}(\bD_\epsilon))}|f'(z)|^2m_2(z)
 \le \Bigl(\sup_{f^{-1}(\overline{\bD_r(a)})}|f'|^2\Bigr)\cdot m_2\bigl(f^{-1}(\bD_r(a))\setminus((g\circ f-\Id)^{-1}(\bD_\epsilon))\bigr),
\end{multline*}
and we are done.
\end{proof}

\begin{lemma}\label{lem:averages}
For any $s_1,s_2\in(0,R)$, any $m_2$-nonnull subset $E$ in $\bD_{s_1}$, any $T>0$,
and any locally Lipschitz function $u$ on $\bC$ such that $u(\bC)\subset[0,T]$,
\begin{multline}
 \frac{\sqrt{m_2(E)}}{\pi R^2}\int_{\bD_{R-s_1}}(T-u)m_2
 -\frac{1}{\sqrt{m_2(E)}}\int_{\bC}u\cdot\bigl(\dive(K_{s_2,R}*\ind_E)\bigr)m_2\\
 \le\|T-u\|_{L^2(E)}
 +\biggl(T\cdot s_2\int_{\bD_{s_1+s_2}}|2\partial_z u|m_2\biggr)^{1/2}.\label{eq:averages}
\end{multline}
\end{lemma}

\begin{proof}
Writing $K=K_{s_2,R}$ and noting that $\bD_{R-s_1}\subset\bigcap_{z\in E}\bD_R(z)$, 
by \eqref{eq:divK} and Fubini's theorem,
\begin{multline*}
 \int_{\bC}u\bigl(\dive(K*\ind_E)\bigr)m_2
 =\int_{\bC}u(w)\Bigl(\int_{\bC}((\dive K)(w-z))\ind_E(z)m_2(z)\Bigr)m_2(w)\\
 =\int_E\int_{\bC}u(w)\cdot(\dive K)(w-z)m_2(w)m_2(z)\\
 =\int_E\int_{\bC}u(w)
 \Bigl(\frac{\ind_{\bD_{s_2}(z)}(w)}{\pi s_2^2}-\frac{\ind_{\bD_R(z)}(w)}{\pi R^2}\Bigr)m_2(w)m_2(z)\\
 =\int_E\biggl(\frac{1}{\pi s_2^2}\int_{\bD_{s_2}(z)}u(w)m_2(w)
 -\frac{1}{\pi R^2}\int_{\bD_R(z)}u(w)m_2(w)\biggr)m_2(z)\\
 =\int_E\biggl(\frac{1}{\pi R^2}\int_{\bD_R(z)}(T-u(w))m_2(w)
 -\frac{1}{\pi s_2^2}\int_{\bD_{s_2}(z)}(T-u(w))m_2(w)\biggr)m_2(z)\\
 \ge\frac{m_2(E)}{\pi R^2}\int_{\bD_{R-s_1}}(T-u)m_2
 -\frac{1}{\pi s_2^2}\int_E\int_{\bD_{s_2}(z)}(T-u(w))m_2(w)m_2(z),
\end{multline*}
so that also by Fubini's theorem again and the Cauchy-Schwarz inequality, we first have
\begin{multline*}
 \frac{\sqrt{m_2(E)}}{\pi R^2}\int_{\bD_{R-s_1}}(T-u)m_2
 -\frac{1}{\sqrt{m_2(E)}}\int_{\bC}u\bigl(\dive(K*\ind_E)\bigr)m_2\\
 \le\frac{1}{\pi s_2^2\sqrt{m_2(E)}}\int_E\int_{\bD_{s_2}(z)}(T-u(w))m_2(w)m_2(z)
 =\frac{1}{\pi s_2^2\sqrt{m_2(E)}}\int_{\bD_{s_2}}\Bigl(\int_E(T-u(z+h))m_2(z)\Bigr)m_2(h)\\
 \le\frac{\sqrt{m_2(E)}}{\pi s_2^2\sqrt{m_2(E)}}\int_{\bD_{s_2}}\Bigl(\|T-u(\cdot+h)\|_{L^2(E)}\Bigr)m_2(h)
 \le\sup_{h\in\bD_{s_2}}\|T-u(\cdot+h)\|_{L^2(E)}\\
 \le\|T-u\|_{L^2(E)}+\sup_{h\in\bD_{s_2}}\|u(\cdot+h)-u\|_{L^2(E)}.
\end{multline*}
Moreover, for every $h\in\bD_{s_2}\subset\bC\cong\bR^2$,
noting that $\partial_{\overline{z}}u=\overline{\partial_z u}$ $m_2$-a.e.\ on $\bC$
and that $\bigcup_{t\in[0,1]}(E+th)\subset\bD_{s_1+s_2}$, we have
\begin{multline*}
 \bigl\|u(\cdot+h)-u\bigr\|_{L^2(E)}^2
 \le \Bigl(\sup_E|u(z+h)-u(z)|\Bigr)\int_E\bigl|u(z+h)-u(z)\bigr|m_2(z)\\
 \le T\int_E\biggl|\Re\int_0^1 h(2\partial_z u)(z+th)\,\rd t\biggr|m_2(z)
 \le T|h|\int_{[0,1]}\int_E\bigl|(2\partial_z u)(z+th)\bigr|m_2(z)m_1(t)\\
 =T|h|\int_{[0,1]}\int_{E+th}\bigl|(2\partial_z u)(w)\bigr|m_2(w)m_1(t)
 \le T\cdot s_2\int_{\bD_{s_1+s_2}}|2\partial_z u|m_2
\end{multline*}
by the fundamental theorem of calculus on line segments (see \eqref{eq:translation}) and Fubini's theorem.
\end{proof}

\subsection{Volume estimate}\label{subsec:volume}

Let us see the volume estimate \eqref{eq:volume} in $2$ steps.
Pick any $f\in\bC(z)$ of degree $d>1$.

\subsection*{Step 1}
Fix any $a=a_f\in\bC$, $r=r_f>0$, and $\epsilon=\epsilon_f>0$ 
as in Lemma \ref{lem:selection}, 
and fix any $R=R_f\ge 2$ such that $f^{-1}(\bD_r(a))\subset\bD_{R/2}(\subset\bD_{R-1})$.

Pick any $n\in\bN$ and any $\sigma<\tau$ in $\bR$, and recall that 
the function $u_n$ on $\bC$
is the pullback under $f^n-\Id$ of 
the function $u_{\sigma,\tau}$ on $\bP^1$
(see \eqref{eq:truncated} and \eqref{eq:pullback}).
When $e^\tau<\epsilon$, we have $u_n=0$ on
$f^{-1}(\bD_r(a))\setminus((f^n-\Id)^{-1}(\bD_\epsilon))$.
Setting 
\begin{gather*}
 F_n:=f^{-1}(\bD_r(a))\setminus\bigl((f^n-\Id)^{-1}(\bD_\epsilon)\bigr),
\end{gather*}
by Lemma \ref{lem:selection}, we have
\begin{gather*}
 0<C_{f,1}:=\frac{(d-1)\pi r^2}{\sup_{f^{-1}(\overline{\bD_r(a)})}|f'|^2}
 \le m_2(F_n)\le m_2(\bD_{R/2})<R^2.
\end{gather*}
For every $R'>0$, by \eqref{eq:zderiv}, we compute
\begin{multline}
 \int_{\bD_{R'}}|2\partial_z u_n|m_2
 =\int_{\bD_{R'}\cap((f^n-\Id)^{-1}(A(e^\sigma,e^\tau)))}\Bigl|\frac{(f^n)'-1}{f^n-\Id}\Bigr|m_2\\
 \le\int_{\bD_{R'}}\Bigl|\frac{(f^n)'-1}{f^n-\Id}\Bigr|m_2
 =\int_{\bD_{R'}}\biggl|\sum_{w\in\bC\cap((f^n-\Id)^{-1}(\{0,\infty\}))}
 \frac{\ord_w(f^n-\Id)}{z-w}\biggr|m_2(z)\\
 \le\sum_{w\in\bC\cap((f^n-\Id)^{-1}(\{0,\infty\}))}
 |\ord_w(f^n-\Id)|\int_{\bD_{R'}}\frac{m_2(z)}{|z-w|}
 \le 2\deg(f^n-\Id)\cdot 2\pi R'\le 4\pi R'(d^n+1),\label{eq:anchornabla}
\end{multline}
where for every $z_0,w\in\bC$,
\begin{multline}
 \int_{\bD_{R'}(z_0)}\frac{m_2(z)}{|z-w|}
 =\frac{\pi (R')^2}{R'}+\int_{\bD_{R'}(z_0)}\Bigl(\frac{1}{|z-w|}-\frac{1}{R'}\Bigr)m_2(z)\\
 \le\frac{\pi (R')^2}{R'}+\int_{\bC}\Bigl(\frac{1}{|z-w|}-\frac{1}{R'}\Bigr)_+m_2(z)
 =\int_{\bD_{R'}(w)}\frac{m_2(z)}{|z-w|}
 =2\pi\int_0^{R'}\frac{t\rd t}{t}=2\pi R'.\label{eq:diskkernel2}
\end{multline}
Pick also any $t>0$ and set $(\sigma,\tau)=(\sigma_t,\tau_t)=(-t,-t/2)$
so $u_n(\bC)\subset[0,(-t/2)-(-t)]=[0,t/2]$, and
set 
\begin{gather*}
E_t:=\bD\cap\bigl((f^n-\Id)^{-1}(\bD_{e^{-t}})\bigr),
\quad\text{on which }u_n=\tau_t-\sigma_t=\frac{t}{2},\quad\text{and}\quad \delta_t:=m_2(E_t),
\end{gather*}
and suppose that 
\begin{gather}
 e^{-t/2}<\epsilon\quad\text{and}\quad
 \delta_t\exp\Bigl(\frac{c_0}{(d-1)}\frac{t}{n}\Bigr)>R^2.\label{eq:bad}
\end{gather}
For $s\in(0,1)$ specified below, 
writing $K=K_{s,R}$, by Lemma \ref{lem:averages} for $(1,s)$, \eqref{eq:anchornabla},
Lemma \ref{lem:directional}, \eqref{eq:L1}, and \eqref{eq:field}, we have
\begin{multline*}
\frac{2}{t}\frac{1}{\pi R^2}\int_{\bD_{R-1}}\Bigl(\frac{t}{2}-u_n\Bigr)m_2
 \le\frac{2}{t\delta_t}\int_{\bC}u_n\dive(K*\ind_{E_t})m_2 
+0+\frac{2}{t}\biggl(\frac{(t/2)s\cdot 4\pi(1+1)(d^n+1)}{\delta_t}\biggr)^{1/2}\\
 \le\frac{2}{t}\frac{2\|(\partial_z K)*\ind_{E_t}\|_1+3\|(\partial_{\overline{z}}K)*\ind_{E_t}\|_1}{\delta_t}\hspace*{200pt}\\
 +4\sqrt{2\pi(2d-2)}\sqrt{\frac{2n}{t}}\frac{\|K*\ind_{E_t}\|_2}{\delta_t}
 +\frac{8\pi(d^n+1)e^{-t/2}}{t}\frac{\|K*\ind_{E_t}\|_\infty}{\delta_t}\\
+\frac{2}{t}\biggl(\frac{(t/2)s\cdot 8\pi(d^n+1)}{\delta_t}\biggr)^{1/2}\\
 \le
\frac{2}{t}\cdot 3\log\frac{eR}{s}
 +4\sqrt{2\pi(2d-2)}\sqrt{\frac{2n}{t}}\biggl(1+\Bigl(\frac{1}{2\pi}\log\frac{R}{\sqrt{\delta_t}}\Bigr)^{1/2}\biggr)+\frac{4(1+2\pi)(d^n+1)e^{-t/2}}{t\sqrt{\delta_t}}\\
+\biggl(\frac{2s\cdot 8\pi(d^n+1)}{t\delta_t}\biggr)^{1/2},
\end{multline*}
and similarly, noting that $t/2-u_n=t/2$
on $F_n:=f^{-1}(\bD_r(a))\setminus\bigl((f^n-\Id)^{-1}(\bD_\epsilon)\bigr)$,
for every $s'=s_n'\in(0,R/2)$ specified below, 
we still have $(t/2-u_n)(\bC)\subset[0,t/2]$ and,
writing $K=K_{s',R}$ here and noting that, 
by \eqref{eq:div} and \eqref{eq:byparts}, 
$\int_{\bC}\dive(K*\ind_{F_n})m_2
 =2\Re\int_{\bC}1\cdot\partial_z(K*\ind_{F_n})m_2
 =-2\Re\int_{\bC}(K*\ind_{F_n})(\partial_z 1)m_2=0$,
by Lemma \ref{lem:averages} for $(R/2,s_n')$,
\eqref{eq:anchornabla}, Lemma \ref{lem:directional}, \eqref{eq:L1}, and \eqref{eq:field},
we also have
\begin{multline*}
 \frac{2}{t}\frac{1}{\pi R^2}\int_{\bD_{R/2}}u_n m_2
 =\frac{2}{\pi R^2t}\int_{\bD_{R/2}}\Bigl(\frac{t}{2}-(\frac{t}{2}-u_n)\Bigr) m_2\\
 \le\frac{2}{t}\frac{\displaystyle\int_{\bC}\Bigl(\frac{t}{2}-u_n\Bigr)\dive(K*\ind_{F_n})m_2}{m_2(F_n)}
 +0+\biggl(\frac{2s_n'}{t m_2(F_n)}\int_{\bD_{R/2+s_n'}}|2\partial_z u_n|m_2\biggr)^{1/2}\\
 \le
\frac{2}{t}\frac{\displaystyle\biggl|\int_{\bC}u_n\dive(K*\ind_{F_n})m_2\biggr|}{m_2(F_n)}
 +\frac{2}{t}\biggl(\frac{(t/2)s_n'\cdot 4\pi(2\cdot(R/2))(d^n+1)}{m_2(F_n)}\biggr)^{1/2}\\
 \le\frac{2}{t}\frac{2\|(\partial_z K)*\ind_{F_n}\|_1+3\|(\partial_{\overline{z}}K)*\ind_{F_n}\|_1}{m_2(F_n)}\hspace*{200pt}\\
 +4\sqrt{2\pi(2d-2)}\sqrt{\frac{2n}{t}}\frac{\|K*\ind_{F_n}\|_2}{m_2(F_n)}
 +\frac{8\pi(d^n+1)e^{-t/2}}{t}\frac{\|K*\ind_{F_n}\|_\infty}{m_2(F_n)}
+\biggl(\frac{2s'\cdot 4\pi R(d^n+1)}{t m_2(F_n)}\biggr)^{1/2}\\
 \le
 \frac{2}{t}\cdot 3\log\frac{eR}{s'}
 +4\sqrt{2\pi(2d-2)}\sqrt{\frac{2n}{t}}\biggl(1+\Bigl(\frac{1}{2\pi}\log\frac{R}{\sqrt{m_2(F_n)}}\Bigr)^{1/2}\biggr)\\
 +\frac{4(1+2\pi)(d^n+1)e^{-t/2}}{t\sqrt{m_2(F_n)}}
+\biggl(\frac{2s'\cdot 4\pi R(d^n+1)}{t m_2(F_n)}\biggr)^{1/2},
\end{multline*}
so that from those two estimates,
\begin{multline}
 \frac{1}{4}=\frac{2}{\pi R^2t}\int_{\bD_{R/2}}\frac{t}{2}m_2
 =\frac{2}{\pi R^2t}\int_{\bD_{R/2}}\Bigl(\frac{t}{2}-u_n\Bigr)m_2
 +\frac{2}{\pi R^2t}\int_{\bD_{R/2}}u_n m_2\\
 \le\frac{2}{t}\frac{1}{\pi R^2}\int_{\bD_{R-1}}\Bigl(\frac{t}{2}-u_n\Bigr)m_2
+\frac{2}{t}\frac{1}{\pi R^2}\int_{\bD_{R/2}}u_n m_2\\
 \le\frac{6}{t}\log\frac{e^2R^2}{ss'}
 +4\sqrt{2\pi(2d-2)}\sqrt{\frac{2n}{t}}
 \biggl(2+\Bigl(\frac{1}{2\pi}\log\frac{R}{\sqrt{\delta_t}}\Bigr)^{1/2}
+\Bigl(\frac{1}{2\pi}\log\frac{R}{\sqrt{m_2(F_n)}}\Bigr)^{1/2}\biggr)\\
 +\frac{4(1+2\pi)(d^n+1)e^{-t/2}}{t}
 \biggl(\frac{1}{\sqrt{\delta_t}}+\frac{1}{\sqrt{m_2(F_n)}}\biggr)\\
 +\biggl(\frac{2s\cdot 8\pi(d^n+1)}{t\delta_t}\biggr)^{1/2}
 +\biggl(\frac{2s'\cdot 4\pi R(d^n+1)}{t m_2(F_n)}\biggr)^{1/2}.\label{eq:unconditional}
\end{multline}
Now let us specify the above $s'$ and $s$ as
\begin{gather*}
  0<s=s_{n,t}:=s'\exp\Bigl(-\frac{c_0}{d-1}\frac{t}{n}\Bigr)<s'=s_n':=\frac{1}{d^n+1}<1\le\frac{R}{2},
\end{gather*}
so that recalling the second assumption in \eqref{eq:bad} on $t$ and $E_t$, 
\begin{gather*}
 0<\frac{s}{s'}=\exp\Bigl(-\frac{c_0}{d-1}\frac{t}{n}\Bigr)
 <\frac{\delta_t}{R^2}<1\quad\text{so}\quad
 1<\frac{R}{\sqrt{\delta_t}}<\sqrt{\frac{s'}{s}}=\exp\Bigl(\frac{c_0}{2(d-1)}\frac{t}{n}\Bigr).
\end{gather*}
Then we have
\begin{gather*}
\begin{aligned}
 \frac{1}{t}\log\frac{e^2R^2}{ss'}
 &=\frac{2}{t}\log\frac{eR}{s'}+\frac{1}{t}\log\frac{s'}{s}
 =\frac{2\log\bigl(eR(d^n+1)\bigr)}{t}+\frac{c_0}{(d-1)n}\\
 &\le\frac{2\log(2eR)+2n\log d}{t}+\frac{c_0}{d-1}
 \le 2\log(2eRd)\frac{n}{t}+\frac{c_0}{d-1}\quad\text{and}
\end{aligned}\\
 \log\frac{R}{\sqrt{\delta_t}}
 <\frac{1}{2}\log\frac{s'}{s}
 =\frac{1}{2}\cdot\frac{c_0}{d-1}\frac{t}{n},
\end{gather*}
and recalling also that $C_{f,1}\le m_2(F_n)$, 
if in addition $t>((2\log d)/(1-c_0))n$, then
\begin{gather*}
\begin{aligned}
 &\frac{(d^n+1)e^{-t/2}}{t}\biggl(\frac{1}{\sqrt{\delta_t}}+\frac{1}{\sqrt{m_2(F_n)}}\biggr)
 <\frac{2d^ne^{-t/2}}{t}\biggl(\frac{1}{R}e^{c_0t/(2(d-1)n)}+\frac{1}{\sqrt{C_{f,1}}}\biggr)\\
 \le&\frac{2}{t}\biggl(\frac{1}{R}+\frac{1}{\sqrt{C_{f,1}}}\biggr)d^ne^{-t/2+c_0t/(2n)}
 \le\frac{2}{t}\biggl(\frac{1}{R}+\frac{1}{\sqrt{C_{f,1}}}\biggr)(de^{-((1-c_0)/2)(t/n)})^n
 <\frac{2}{t}\biggl(\frac{1}{R}+\frac{1}{\sqrt{C_{f,1}}}\biggr)\cdot 1,
\end{aligned}\\
 \frac{s(d^n+1)}{\delta_t}=\frac{s/s'}{\delta_t}
 <\frac{\delta_t/R^2}{\delta_t}=\frac{1}{R^2},
 \quad\text{and}\quad
 \frac{s'(d^n+1)}{m_2(F_n)}
 \le\frac{1}{C_{f,1}}.
\end{gather*}
Once these estimates are at our disposal, we further compute \eqref{eq:unconditional} as
\begin{multline*}
 \frac{1}{4}\le 6\Bigl(2\log(2eRd)\frac{n}{t}+\frac{c_0}{d-1}\Bigr)\\
 +4\sqrt{2\pi(2d-2)}
 \biggl(2\sqrt{\frac{2n}{t}}
 +\Bigl(\frac{2}{2\pi}\cdot\frac{c_0}{2(d-1)}\Bigr)^{1/2}
 +\Bigl(\frac{2}{2\pi}\log\frac{R}{\sqrt{C_{f,1}}}\Bigr)^{1/2}\sqrt{\frac{n}{t}}\biggr)\\
 +8(1+2\pi)\biggl(\frac{1}{R}+\frac{1}{\sqrt{C_{f,1}}}\biggr)\frac{1}{t}
 +\Bigl(\frac{2\cdot 8\pi}{R^2}\Bigr)^{1/2}\sqrt{\frac{1}{t}}
 +\Bigl(\frac{2\cdot 4\pi R}{C_{f,1}}\Bigr)^{1/2}\sqrt{\frac{1}{t}}.
\end{multline*}
Hence in the case that not only \eqref{eq:bad} but also 
$t>((2\log d)/(1-c_0))n$ or equivalently 
\begin{gather*}
 \sqrt{\frac{n}{t}}<\sqrt{\frac{1-c_0}{2\log d}} 
\end{gather*}
holds, noting that for $c_0$ in Theorem \ref{th:volume},
$6c_0+4\sqrt{2c_0}<(2+4\sqrt{2})c_0+4\sqrt{2c_0}<1/4$, we have
\begin{multline*}
 0<\Bigl(\frac{1}{4}-\frac{6c_0}{d-1}-4\sqrt{2c_0}\Bigr)\sqrt{\frac{t}{n}}
 \le\biggl(12\log(2eRd)
 +8(1+2\pi)\Bigl(\frac{1}{R}+\frac{1}{\sqrt{C_{f,1}}}\Bigr)\biggr)\sqrt{\frac{1-c_0}{2\log d}}\\
 +4\sqrt{2\pi(2d-2)}
 \biggl(2\sqrt{2}+\Bigl(\frac{2}{2\pi}\log\frac{R}{\sqrt{C_{f,1}}}\Bigr)^{1/2}\biggr)
 +\Bigl(\frac{2\cdot 8\pi}{R^2}\Bigr)^{1/2}
 +\Bigl(\frac{2\cdot 4\pi R}{C_{f,1}}\Bigr)^{1/2},
\end{multline*}
where the right hand side is independent of both $n$ and $t$.

\subsection*{Step 2}
Set $\iota(z)=1/z\in\PGL(2,\bC)$. 
For every $z\in\bD$ and every $w\in\bC$, 
$(1+|z|^2)(1+|w|^2)\le 2(1+(|z|+|z-w|)^2)\le 2(1+(2\max\{1,|z-w|\})^2)$,
so that $\min\{1,|z-w|\}\le\sqrt{10}[z,w]_{\bP^1}$.
Pick any $f\in\bC(z)$ of degree $d>1$.
Then for every $n\in\bN$ and every $s-\log\sqrt{10}>((2\log d)/(1-c_0))n$,
\begin{multline*}
 \frac{\omega_{\FS}\bigl(\{[f^n,\Id]_{\bP^1}<e^{-s}\}\bigr)}
 {e^{-c_0s/((d-1)n)}}
 \le\frac{\sqrt{10}^{c_0/(d-1)}}{\pi}
 \biggl(\frac{m_2\bigl(\bD\cap(f^n-\Id)^{-1}(\bD_{e^{-s+\log\sqrt{10}}})\bigr)}
 {e^{-c_0(s-\log\sqrt{10})/((d-1)n)}}\\
 +\frac{m_2\bigl(\bD\cap((\iota\circ f\circ\iota^{-1})^n-\Id)^{-1}(\bD_{e^{-s+\log\sqrt{10}}})\bigr)}{e^{-c_0(s-\log\sqrt{10})/((d-1)n)}}\biggr),
\end{multline*}
where the right hand side is bounded independently of both $s$ and $n$
by the estimates in Step 1, so that the desired estimate \eqref{eq:volume} holds. 

\subsection{Optimal order of the decay rate}
For every $d>1$, let $f(z)=z+z^d$. For every $c>2/d$ and every $s\ge 0$,
\begin{multline*}
 \frac{\omega_{\FS}\bigl(\{[f,\Id]_{\bP^1}<e^{-s}\}\bigr)}{e^{-cs}}
 \ge\frac{\omega_{\FS}\bigl(\{|z|<e^{-s/d}\}\bigr)}{e^{-cs}}
 =e^{cs}\cdot 2\int_0^{e^{-s/d}}\frac{r\,\rd r}{(1+r^2)^2}\\
 =e^{cs}\Bigl(1-\frac{1}{1+e^{-2s/d}}\Bigr)
 =\frac{e^{(c-2/d)s}}{1+e^{-2s/d}}\to\infty
 \quad\text{as }s\to\infty,
\end{multline*}
where the first inequality is by $[f(z),z]_{\bP^1}\le |f(z)-z|=|z|^d$ on $\bC$.

Now the proof of Theorem \ref{th:volume} is complete. \qed

\section{Proof of the inequality in \eqref{eq:equidist}}\label{sec:equidistribution}
The deduction of the inequality in \eqref{eq:equidist} is by repeated integration by parts.
For completeness, we include a proof.
Let $f\in\bC(z)$ be a rational function on $\bP^1$ of degree $d>1$.
Let us also denote by $\|\cdot\|$ the Euclidean norm on $\bC^2$.
For every local holomorphic section $Z$ on an affine chart of $\bP^1$
of the canonical projection 
$\bC^2\setminus\{(0,0)\}\to\bP^1$, noting that $\rd\rd^c\log\|Z\|=\omega_{\FS}$, 
for every $n\in\bN$, we have
$\rd\rd^c\log[f^n,\Id]_{\bP^1}
 =[f^n=\Id]-(f^n)^*\omega_{\FS}-\omega_{\FS}$ and, for every $w\in\bP^1$,
$\rd\rd^c\log[f^n,w]_{\bP^1}=(f^n)^*\rd\rd^c(\log[\cdot,w]_{\bP^1})
=(f^n)^*\delta_w-(f^n)^*\omega_{\FS}$ 
on $\bP^1$. Recalling $C_f:=\sup_{\bP^1}((f^*\omega_{\FS})/\omega_{\FS})>0$ and
$C_\omega:=\bigl|\int_{\bP^1}\log[w,\cdot]_{\bP^1}\omega_{\FS}\bigr|>0$
for any $w\in\bP^1$, for every $k\in\bN\cup\{0\}$, we have 
\begin{gather*}
 -\frac{C_f C_\omega}{2}=\frac{C_fC_\omega}{2}+C_f\int_{\bP^1}\log[f^k(\cdot),w]_{\bP^1}\omega_{\FS}(w)
 \le\frac{C_fC_\omega}{2}+\int_{\bP^1}\log[f^k(\cdot),w]_{\bP^1}(f^*\omega_{\FS})(w)
\le\frac{C_fC_\omega}{2}
\end{gather*}
on $\bP^1$, and in turn
for every $C^2$ test function $\phi$ on $\bP^1$, so that $\int_{\bP^1}\rd\rd^c\phi=0$,
as in \cite[(4.1) and the subsequent computation, p.~611]{DrasinOkuyama07}, 
by integration by parts and Fubini's theorem, we have
\begin{multline*}
 \biggl|\int_{\bP^1}\phi\bigl((f^{k+1})^*\omega_{\FS}-d(f^k)^*\omega_{\FS}\bigr)\biggr|
 =\biggl|\int_{\bP^1}\biggl(\int_{\bP^1}\phi\bigl((f^k)^*\delta_w-(f^k)^*\omega_{\FS}\bigr)\biggr)(f^*\omega_{\FS})(w)\biggr|\\
 =\biggl|\int_{\bP^1}\biggl(\int_{\bP^1}\log[f^k(z),w]_{\bP^1}\,(f^*\omega_{\FS})(w)
 +\frac{C_f C_\omega}{2}\biggr)\rd\rd^c\phi(z)\biggr|
 \le\frac{C_f C_\omega}{2}\sup_{\bP^1}\biggl|\frac{\rd\rd^c\phi}{\omega_{\FS}}\biggr|.
\end{multline*}
Hence recalling $\mu_f=\lim_{k\to\infty}(f^k)^*\omega_{\FS}/d^k$,
for every $n\in\bN\cup\{0\}$, we have
\begin{gather*}
 \biggl|\int_{\bP^1}\phi\bigl((f^n)^*\omega_{\FS}-d^n\mu_f\bigr)\biggr|
 \le\sum_{k=n}^{\infty}\frac{d^n}{d^{k+1}}\biggl|\int_{\bP^1}\phi\bigl((f^{k+1})^*\omega_{\FS}-d(f^k)^*\omega_{\FS}\bigr)\biggr|
 \le
 \frac{C_f C_\omega}{2(d-1)}\sup_{\bP^1}\biggl|\frac{\rd\rd^c\phi}{\omega_{\FS}}\biggr|,
\end{gather*}
and in turn by integration by parts,
\begin{multline*}
 \biggl|\int_{\bP^1}\phi\,\Bigl(\frac{[f^n=\Id]}{d^n+1}-\mu_f\Bigr)\biggr|\\
 =\frac{1}{d^n+1}\biggl|\int_{\bP^1}\log[f^n,\Id]_{\bP^1}\,\rd\rd^c\phi
 +\int_{\bP^1}\phi\bigl((f^n)^*\omega_{\FS}-d^n\mu_f\bigr)
 +\int_{\bP^1}\phi(\omega_{\FS}-\mu_f)\biggr|\\
 \le\biggl(\sup_{\bP^1}\Bigl|\frac{\rd\rd^c\phi}{\omega_{\FS}}\Bigr|\biggr)
 \cdot\frac{|m(f^n,\Id)|+\dfrac{C_f C_\omega}{d-1}}{d^n+1},
\end{multline*}
as required. \qed

\begin{acknowledgement}
 This research was partially supported by JSPS Grant-in-Aid for Scientific Research (C), 23K03129, and
by the Research Institute for Mathematical Sciences,
an International Joint Usage/Research Center at Kyoto University.
\end{acknowledgement}

\end{document}